\documentclass[11pt]{article}
\usepackage{hyperref}
\usepackage{amsmath,amsthm,amsfonts,amssymb,amscd,url}
\usepackage[capitalize]{cleveref}
\usepackage{graphics,xcolor}
\numberwithin{equation}{section}
\input{xy} \xyoption{all}
\usepackage[latin1]{inputenc}

\usepackage{enumerate}
\usepackage{hyperref}
\usepackage{epsfig} 
\input{xy} \xyoption{all} 
\usepackage{mathrsfs}  

\def\diag {\mathrm{\diag}\, }

\def \cC{{\mathscr C}}
\def \cV{{\mathcal V}}

\def \cP{{\mathscr P}}
\def \cT{{\mathcal T}}

\def \cO{{\mathcal O}}

\def\qand{\quad \text{and}\quad}
\def\Diff{\mathrm{Diff}}

\def\R{\mathbb R}

\def\N{\mathbb N}

\def\I{\mathbb I}

\def\cU{\mathcal U}

\def\cO{\mathcal O}
\def\cC{\mathcal C}
\def\cU{\mathcal U}

\usepackage{bm}

\usepackage{mathtools}
\def\trans{\cap\kern-0.7em|\kern0.7em}

\newtheorem{proposition}{Proposition}%[section]

\newtheorem{theorem}[proposition]{Theorem}
\newtheorem*{theorem*}{Theorem}
\newtheorem*{claim*}{Claim}
\newtheorem*{remark*}{Remark}

\newtheorem{lemma}[proposition] {Lemma}
\newtheorem*{lemma*}{Lemma}

\crefname{sublemma}{sublemma}{Sublemmas}
\newtheorem{fact}[proposition]{Fact}

\theoremstyle{remark}

\newtheorem{remark}[proposition]{Remark}

\DeclareTextFontCommand{\emph}{\em\bf}
\begin{document}
\title{Typicality of $C^\infty$-maps displaying a fast growth of the number of periodic points}

\author{Pierre Berger}

\date{\today}

\maketitle

\begin{abstract}
We show the existence of $C^\infty$-generic families of maps which display a super-exponential growth of the number of periodic points. This disproves a conjecture by  Arnold from 1994.
\end{abstract}

In \cite{Ar94}, Arnold conjectured\footnote{Many Arnold's problems are related to many of his questions \cite[Problems 1992-13, 1994-47,  1992-14, 1994-48]{Ar00}.} that the number of periodic points of a mapping of class $C^\infty$  grows almost always not faster than some exponential function of the period. He specified that ``almost always" means ``for almost all (in the sense of the Lebesgue
measure) parameter values in each generic family of mappings depending on
sufficiently many parameters.''

 In this note, we %use \cite[Thm B]{BB26} %and parametric developments of \cite{Ka00,GST07,Be26} 
 %to 
 show that this conjecture is false:
   \begin{theorem*}\label{thmArnold}
For every surface $M$, there exists an open subset $\cU \subset  C^\infty (M,M)$ such that for every increasing sequence of integers     $(N_n)_n$,  for every compact manifold $\cP$,  a $C^\infty$-generic family $(f_p)_{p\in \cP}$  of maps $f_p\in \cU$ satisfies the following property for Lebesgue almost every $p\in \cP$:
\begin{equation}\tag{Fast Growth}
 \limsup_{n\to \infty}  \frac1{N_n} \text{Card}\,  \{\text{hyperbolic fixed points   of }f_p^n\}\ge 1\; .\end{equation}
 \end{theorem*}
 \begin{remark}\label{rmk1} The set $\cU$ is of the form $\cU=C^\infty (M,M)\cap \hat \cU$ with $\hat \cU$ an open subset of $C^2 (M,M)$.\end{remark} 
The problem about the  typical growth of the number of periodic points enjoys a long tradition. 
A first remarkable result dates back to Artin and Mazur \cite{AM65,K99} who used algebraic geometry to show the existence of a $C^\infty$-dense set $\mathcal D$ in $\Diff^\infty(M)$ formed by maps with  at most exponential growth of the number of periodic points. 
 This led also Smale \cite{Sm}  to wonder if a typical dynamical system has its number of periodic points growing at most exponentially. This turns out to be true in dimension 1 by \cite{MdMvS92,KH07}.

On the other hand, whenever $2\le r<\infty$ and $\dim M\ge 2$, Kaloshin  \cite{Ka00}  proved the local  genericity  of diffeomorphisms in  $\Diff^r(M)$ satisfying the (Fast Growth) property, by using chains of homoclinic tangencies. The $r=\infty$ case was carried out by \cite{Tu15,BerPer}.  Other works \cite{KS06,BerPer,AST20} used heterodimensional cycles instead of homoclinic tangencies to show the local  genericity  of  the (Fast Growth) property.

The first work addressing the typicality of the fast growth for parameter families, was done by Asaoka  \cite{As16}, in the setting of surface symplectomorphisms. His argument uses the persistence of KAM circles.  The typicality of the fast growth for parameter families of dissipative maps was then addressed by  \cite{BerPer} using $\lambda$-parablenders and the Arnold-Yoccoz' theorem on conjugacy of circle maps. To be precise, the latter theorem was proved for the finite regular case and for generic families in an open set (and so involving an unfolding toward a certain prescribed direction). Here, the main theorem shows   the case $r=\infty$ and moreover for generic families toward  ``any direction". Also the above  \cref{rmk1} implies the same typicality holds for any  finite regular case $2\le r<\infty$.

To prove the theorem, we will apply \cite[Thm B]{BB26} to obtain persistent chain of tangencies, and 
%deduce  the typicality  of the fast growth property by proving
then prove  a parametric version of a new method \cite[Proof of Thm 2.3]{Be26} involving   renormalization {\em \`a la} Gonchenko-Shilnikov-Turaev \cite{GST07}. This new argument is much shorter than~\cite{BerPer}.

\begin{proof}[\emph{Proof of the main theorem}] The definition of the open subset $\cU$ is given by:
 \begin{theorem}[{\cite[Thm B]{BB26}}]\label{thmC}
 For every surface $M$, there exists a nonempty open set $\cU \subset C^\infty(M,M)$ such that for every compact manifold $\cP$,  for any $L\ge 1$, there is a $C^\infty$-dense subset of  families $(f_p)_{p\in \cP}$ of maps in $\cU$ which  display,  at   Lebesgue a.e. $p\in \cP$, an area-contracting hyperbolic saddle fixed point  with $L$ distinct persistent quadratic homoclinic tangencies.  Moreover, the restriction of the dynamics  to a neighborhood of the closure of the homoclinic orbits   is a local diffeomorphism. 
 \end{theorem}
More precisely, this theorem means that   for Lebesgue almost every  $p_o\in \cP$, there are $L$  quadratic homoclinic tangencies $(T^{(i)}_{p_o})_{1\le i \le L}$ whose orbits are different and such that for every $i$,  the quadratic homoclinic tangency $T^{(i)}_{p_o}$ persists on a  neighborhood $\cP'$ of $p_o\in \cP$. 
Also in this Theorem, the open subset $\cU$ is a trace of an open subset of $C^2(M,M)$, see \cite[Rmk 1.2]{BB26}.

Let $\cU_\cP$ be the space of $C^\infty$-families $(f_p)_{p\in \cP}$  of maps $f_p\in \cU$. The topology of $\cU_\cP$ is the initial topology given by the inclusion $(f_p)_{p\in \cP}\in \cU_\cP\hookrightarrow [(x,p)\mapsto f_p(x)]\in C^\infty(M\times \cP, M)$. 

We will show below the following:
\begin{claim*}\label{theclaim}
For every   $n_o\ge 1$, every $f_\cP=(f_p)_{p\in \cP}\in \cU_\cP$,   and every  neighborhood $\cV$ of $f_\cP$, there exists $\tilde f_\cP \in  \cV$, an open subset   $\cP'\subset \cP$ of relative measure $>1- 1/n_o$,  a locally constant function $n: \cP'\to \N_{>n_o}$   and a $C^\infty$-family $(\Gamma_p)_{p\in \cP'}$ of curves such that:

For every $p\in \cP'$, the restriction $\tilde f_p^{n(p)}|\Gamma_p= \text{id}$  and the curve $\Gamma_p$ is normally contracted. 
\end{claim*} 
This claim enables us to conclude   because we can perturb  $\tilde f_p$ so that it displays  $N_{n(p)}$ saddle periodic points in $\Gamma_p$. Hence the set of families $\cO_{n_o}$  in $\cU_\cP$  having more than $N_{n}$-periodic points for some $n\ge n_o$  at a parameter set of measure $>1-1/n_o$ is open and dense. Therefore, the intersection $\bigcap_{n_o\ge 1} \cO_{n_o}$ is generic and formed by families satisfying the conclusion of the main theorem. \end{proof} 

\begin{proof}[Proof of the Claim] By definition of the $C^\infty$-topology, we can assume that $\cV$ is the trace of a 
 $C^r$-neighborhood of the family  $f_\cP$ for an $r<\infty$. By \cref{thmC} %\cite[Thm B]{BB26} 
with $L=2r$, up to a $C^\infty$ small perturbation, the family satisfies the following property.  
For a.e. parameter $p_o\in \cP$,  there is an open neighborhood $V_{p_o}$ of $p_o$ on which an area-contracting hyperbolic saddle fixed point  of $(f_p)_{p\in V_{p_o}}$ displays $L$ distinct persistent quadratic homoclinic tangencies.  We can extract a partition from this covering:
\begin{fact}\label{open-partition} There exists an open partition $(\cP_i)_i$ of a.e. $\cP$  on which  $(f_p)_{p\in \cP_i }$ displays $L$ distinct persistent quadratic homoclinic tangencies. 
\end{fact} 
\begin{proof}When $\cP= [0,1]^d$, for every $p\in \bigcup_{p_o}   V_{p_o}$, there exists a maximal open dyadic cube $\cP_p\ni p$ which is contained in one of the $V_{p_o} $. Observe that the $(\cP_p)_p$  are equal or disjoint and covers a.e. $\cP$. Hence  $(\cP_p)_p$ is actually a countable family $(\cP_i)_i$ which satisfies the fact. 
This implies the general case because any  manifold $\cP$   displays  a  partition by cubes mod 0.
 \end{proof}  
 \begin{remark}\label{linear} Likewise, we can assume that the saddle fixed  point is linearizable with a linearization depending smoothly on $p$ in each $\cP_i$.  Indeed, prevalently the  
 eigenvalues  of the saddle point are not resonant, and so a local  smooth perturbation makes it linearizable \cite{Se85} on an open subset of of full Lebesgue measure.  
  \end{remark}
We choose a finite set of indices $\I$ such that the relative measure of $\bigcup_{i\in \I} \cP_i$ is $>1-\tfrac1{2n_o}$. To finish the proof, it suffices to perform $C^r$-perturbations of $f_{\cP} $ localized in each $\cP_i$, such that on a subset of relative measure $>1-\tfrac1{2n_o}$ of $\cP_i$ the families satisfy the conclusion of the claim. 

We recall that the family $f_{\cP_i}=(f_p)_{p\in \cP_i}$ has an area-contracting fixed point $Q$ which displays $L$ distinct persistent, quadratic homoclinic tangencies. So we can add $L$ parameters to this family to unfold them non-degenerately.  
This forms a family $f_{\cP_i\times \cT}=(f_{p,t})_{(p,t)\in \cP_i\times \cT}$, with $\cT=   (-1,1)^L$, such that 
$f_{p,0}=f_p$ for every $p\in \cP_i$.
 As the dynamics is a local diffeomorphism nearby the homoclinic orbits, 
we will extend the  Gonchenko-Shilnikov-Turaev theory~\cite{GST07,BFP23}  to obtain the following parametric version:
 \begin{theorem}\label{GST thm} 
For every $R>0$, there exist an arbitrarily $C^\infty$-small  smooth family $(E_{p})_{p\in \cP_i}$ of   embedding of $[-R,R]^L$ into $\cT$ and a $C^\infty$-small family of functions $(R_{p,E})_{p\in \cP_i, E\in [-R,R]^L}$ such that a restriction of  $ f_{p,t}^n $ is conjugate to:
\[ F_{p,t} : (X,Y)\in [-R,R]^2\mapsto (E_o +E_1 \cdot X + \cdots  + E_{L-1} \cdot X^{L-1} , 0 )+R_{p,E}(X,Y)\; ,\]
where  $E=(E_i)_i$ are the coordinates of $E_p(t)$. 
\end{theorem} 
 Hence, there is a $C^\infty$-small   function $\tau: \cP_i\to \cT$ such that the renormalization  $F_{p,\tau(p)}$ is $C^\infty$-close to the constant family $(X,Y)\mapsto  (X+ X^{L-1},0)$.
More precisely, using the implicit function theorem, we can obtain a family of maps $(F_{p, \tau(p)})_{p\in \cP}$ which  displays a semi-parabolic fixed point $\Omega_p$ near $0$ with  a strong stable direction and a central local manifold  along which the derivatives $\partial_x^\ell  F_{p,\tau(p)} (\Omega_p)$ vanish for $2\le \ell \le L-2$, but is positive for $\ell = L-1$.  Hence this fixed point is   topologically unstable along its central manifold (indeed $L=2r$ is even). Then a central manifold 
nearby this point is a local unstable manifold and so is $C^\infty$-smooth. 
Hence after an arbitrarily $C^r$-small $C^\infty$-perturbation of $F_{p,\tau(p)}$ and so $f_p$,  we obtain a normally contracted curve on the surface along which the dynamics is the identity.
 \end{proof} 
 \begin{proof}[Proof of \cref{GST thm}]   We recall that a saddle point $P$ of a local diffeomorphism  $f$ has a homoclinic tangency of multiplicity  $k$ if there is a chart in which 
 $W^s_{loc} (P;f)\equiv(-2,2)\times \{0\}$ and  a segment of $W^u(P;f)$ is the graph of a function $w$ defined on a neighborhood of $1$ and such that
 \[0=w(1)=Dw(1)= \cdots= D^k w(1)\qand  D^{k+1} w(1)=1\; .\]
A non-degenerate unfolding of this tangency is a parameter family $(f_t)_{t\in (-1,1)^k}$ such that $f_o=f$, and for $t=(t_\ell)_{0\le \ell< k}$,  in the latter chart  $W^s_{loc} (P;f_t)\equiv(-2,2)\times \{0\}$ and  a segment of $W^u(P;f_t)$ is the graph of a function $w_t$ defined on a neighborhood of $1$ and such that
\[ w_t(1+x)= \sum_{\ell =0}^{k-1} t_\ell  \cdot  x^\ell + x ^{k+1} + O(x^{k+2})\; .\]

 The following is a parametric version of \cite[Lem. 5]{GST07}:
 \begin{lemma} 
There  exists a sequence of functions $\tau_k: \cP\to \cT$ which converges to $0$ in $C^\infty$  such that 
for $f_{p,\tau_k(p)}$, the local unstable and stable manifolds of $Q_p$ display a homoclinic tangency of multiplicity  $L$. Moreover, when this tangency unfolds non-degenerately in the family $(f_{p,\tau_k(p)+t})_{t\in \cT}$. 
\end{lemma}
\begin{proof} 
This lemma is proven by induction on $L$. While the step $L=1$ is obvious. The step $L\to L+1$  follows the  scheme of the proof of  \cite[Lem. 5]{GST07}. Yet we shall add a parameter dependence and, on the other hand, we can simplify their argument using that we are in   the  $C^\infty$-setting and that by   \cref{linear},  the saddle point is linearizable with a linearization depending smoothly on $p$.

 Let $|\gamma| >1> |\lambda| $ be the fixed point  eigenvalues; here $\gamma$ and $\lambda $ are functions of the parameters $p,t$. In a linearizing chart,  the dissipative saddle fixed point is  $0\in \R^2$, its local unstable and stable  manifolds are $\{0\}\times (-2,2)$ and $(-2,2)\times \{0\}$. Also, up to taking iterates, we can assume that folding  segments $\Gamma^u_p$ 	and $\Gamma^s_p$  of unstable and stable  manifolds of $0$  have the following form:
\[ \Gamma^u_{p,t}:=\{ (x,y): y = t_o +\cdots + t_{L-1} (x-1)^{L-1} +d (x-1)^{L+1}  + O ((x-1)^{L+2})\}\]
\[\qand  \Gamma^s_{p,t}:=\{ (x,y):  x = t_L  + \hat d (y-1)^2 +O((y-1)^3)\}\; ,\]
where  $d$ and $\hat d$ are non-vanishing smooth functions of the parameters $p,t$
and 
where $O((y-1)^3)$ denotes $(y-1)^3$ times a $C^\infty$-function of $x,y,p,t$ and likewise for $O((x-1)^{L+2})$.
  In these coordinates, an iterate $ f_{p,t}^k(x,y)$ equals $(\lambda^k  x,  \gamma^k y)$; it  is the composition of $L_{p,t}(x,y)=
 ( x,\gamma^k y)$ with $\Lambda_{p,t}(x,y)= (\lambda^k x, y)$.  Hence the union of $f_{p,t}^k(\Gamma^u_{p,t})$ with 
 $\Gamma^s_{p,t}$ is diffeomorphic to the union  of $\tilde \Gamma_{p,t}^u:= L_{p,t}(\Gamma_{p,t}^u)$ with $\tilde \Gamma_{p,t}^s := \Lambda_{p,t}^{-1} ( \Gamma_{p,t}^s)$:
\[ \tilde \Gamma^u_{p,t} :=\{ (x,y):  \gamma^{-k} y = t_o +\cdots + t_{L-1} (x-1)^{L-1} +d (x-1)^{L+1}  + O ((x-1)^{L+2})\}\]
\[\qand \tilde \Gamma^s_{p,t}:=\{ (x,y):  \lambda^k x = t_L  + \hat d(y-1)^2 +O((y-1)^3)\}\; .\]
We proceed to the coordinate change:
\[ x= 1- \sqrt[2L+1]{ \frac{\lambda^k  \gamma^{-2k}}{\hat d^2 d} }X \qand 
y = 1  +(-1)^{L+1}   \sqrt[2L+1]{ \frac{\lambda^{k(L+1)}  \gamma^{-k}}{\hat d^{L+1} d} } Y\; .\]
in which the curves $\tilde \Gamma^u_{p,t}  $ and $\tilde \Gamma^s_{p,t} $  are the following:
%(compare with \cite[eq.  3.32-3.34]{GST07}):
\[\cC^u:=\{ Y= M_o+M_1+\cdots +M_{L-1} X^{L-1} +X^{L+1} +o(1)\}\]
\[\cC^s:=\{X= N- Y^2 +o(1)\} \]
where 
$o(1)$ are $C^\infty$-small functions of $(p,t,X,Y)$ when $k$ is large and
with $t_o':= t_o -\gamma^{-k}$,  $t_L':= t_L- \lambda^k$ and $t_j'=t_j\quad \forall 1\le j \le L$ it holds:
\[ M_j = t_j' \cdot a_j    \cdot \lambda_p ^{- k (L+1-j)/(2L+1)} \gamma_p^{2k (L+1-j)/(2L+1)} \quad \forall 0\le j\le L-1,\]
\[ N = t_L' \cdot a_L   \cdot \lambda_p ^{- k (2L+2)/(2L+1)} \gamma_p^{2k /(2L+1)},\]
for non-vanishing smooth functions $(a_j)_{0\le j\le L}$ of $(p,t)$  which do not depend on $k$. 
Then \cite[eq.  3.36]{GST07} provides bounded, explicit expressions of the parameter $N$ and of the $X$-coordinate $X^*$ at which the graph $\cC^u$ and one of the graphs  $\cC^s=\{ Y= \pm \sqrt{N-X+o(1)}\}$ have the same $L^{th}$ and $(L+1)^{th}$-derivatives (which are respectively $(L+1)! X^*+o(1) $ and $(L+1)!+o(1)$). From this we obtain  bounded expressions for the $L^{th}$  first variables $(M_i)_i$ to obtain a tangency of order $L+1$. When $k$ is large, the above expressions implies that  $N$ and the $(M_i)_i$  are small functions of the parameters $p$ and $t$. \end{proof}
Let us complete the proof of the theorem. As in the proof of the lemma, in a linearizing chart,   the dissipative saddle fixed point is  $0\in \R^2$, its local unstable and stable  manifolds are $W^u(0; f_{p,t})= \{0\}\times (-2,2)$ and $W^s(0; f_{p,t})=  (-2,2)\times \{0\}$. Also a neighborhood  of $(0,1)$ in $W^u(0; f_{p,t})= \{0\}\times (-2,2)$   is sent by an iterate $\phi_{p,t}$ of $f_{p,t}$ tangent to $W^s(0; f_{p,t})$ at $(1,0)$ with multiplicity $L$ and unfolded non-degenerately when $t$ varies. Up to a reparametrization of $\cT$, this implies that the iterate $\phi_{p,t}$ of $f_{p,t}$ has the form:
\[ \phi_{p,t}(x,1+y) = \left(1+O(x)+O(y), \sum_{i=0}^{L-1} t_i  \cdot  y^i +O (y^{L+1}) +O(x)\right)\]
where $O(x)$ denotes $x$ times a $C^\infty$-function of $x,y,p,t$, and $O (y^{L+1})$ denotes  $y^{L+1}$  times a $C^\infty$-function of $x,y,p,t$.  Again we denote by $|\lambda|<1<|\gamma|$ the eigenvalues of the saddle point; they depend on the parameter $(p,t)$. 
In the linearizing coordinates, the map $f_{p,t}$ is the linear map $L(x,y)=(\lambda\cdot  x, \gamma\cdot  y)$. Hence the following is an iterate of $f_{p,t}$:
 \[ L^k\circ \phi_{p,t}(x,1+y) = \left(\lambda^k+ 
 O(\lambda^k x)+O(\lambda^k y), \gamma^k \sum_{i=0}^{  L-1} t_i \cdot y^i +O (\gamma^k  \cdot  y^{L+1}) +O(\gamma^k  x)\right)\; .\]
  We put $\sigma:=   \gamma^{-k/(L-1/2)}$, let $x_o$ be the fixed point of $\lambda^k+ 
 O(\lambda^k x)$ and:
  \[
  x=: x_o+ \sigma \sqrt{\frac{|\lambda^k|}{| \gamma^k|}}   X \; , \quad y= 1+ \sigma Y \;, \quad  t_o=: \gamma^{-k} + \gamma^{-k}  \sigma  \cdot E_o, 
\quad 
  t_i= \sigma^{1-i}  \gamma^{-k} E_i  \text{ for $1\le i\le L-1$} .\]
  Hence, in these coordinates, when $k$ is large, we have:
 \begin{multline*} 
  L^k\circ \phi_{p,t}(X,Y) \\
  = \left(
 O(\lambda^k X)+O(\sqrt{|\lambda^k \gamma^k|} \cdot Y)
,   \sum_{i=0}^{L-1}E_i \cdot  Y^i +
 O (\sigma^{L}\gamma^k  \cdot  Y^{L+1}) +O( \sqrt{|\lambda^k \gamma^k|} \cdot  X)+O(\gamma^k x_o)\right)\; .\end{multline*} 
Note that $x_o$ is $\lambda^k$-$C^r$-small for every $r$ when $k\to \infty$. Also,  $|\lambda \gamma|<1$ as the fixed point is area contracting and so when $k$ is large $|\lambda^k \gamma^k|$  is small. So are  its square root and $\gamma^k x_o$.   Also note that $\sigma^{L}\gamma^k =   \gamma^{-kL/(L-1/2)+k}$ is small when $k$ is large. Hence we obtained the desired form. 
 \end{proof}

\noindent  \emph{A.I. Declaration.} Generative AI has \emph{not} been used for this work.

\begin{center}  
\begin{tabular}{c}
\emph{\normalsize Pierre Berger}\\
\small \texttt{pierre.berger@imj-prg.fr} \\
\small
 Sorbonne Universit\'e, Universit\'e de Paris, CNRS,  \\
\small Institut de Math\'ematiques de Jussieu-Paris Rive Gauche \\
\end{tabular}
\end{center}

\end{document}